\documentclass[11pt,a4paper]{article}
\usepackage[textwidth=156mm,textheight=236mm,centering,headheight=15pt,headsep=7mm]{geometry}
\usepackage{amsmath,amssymb,amsthm,pict2e}
\usepackage{fancyhdr,float}
\usepackage[hidelinks]{hyperref}
\usepackage[figure]{hypcap}
\hypersetup{pdfauthor={Feng L\"u, Junfeng Xu},
  pdftitle={Hypertranscendence of the Riemann zeta function over its field of small functions}}
\newtheorem{theorem}{Theorem}[section]
\newtheorem{lemma}[theorem]{Lemma}
\newtheorem{proposition}[theorem]{Proposition}
\newtheorem{corollary}[theorem]{Corollary}
\theoremstyle{remark}
\newtheorem{remark}[theorem]{Remark}
\newcommand{\C}{\mathbb C}
\newcommand{\K}{\mathcal S_{\zeta}}
\newcommand{\dd}{\mathop{}\!\mathrm d}
\newcommand{\mean}[1]{\left\langle #1\right\rangle_H}
\newcommand{\norm}[1]{\left\lVert #1\right\rVert_{\infty}}
\newcommand{\Rea}{\operatorname{Re}}
\newcommand{\Ima}{\operatorname{Im}}
\numberwithin{equation}{section}
\allowdisplaybreaks[1]
\begin{document}
\thispagestyle{plain}
\begin{center}
{\LARGE\bfseries Hypertranscendence of the Riemann zeta function\\[3pt]
over its field of small functions\par}
\medskip
{\large Feng L\"u\textsuperscript{1}\qquad Junfeng Xu\textsuperscript{2,*}\par}
\medskip
{\small
\textsuperscript{1}College of Science, China University of Petroleum,
Qingdao, Shandong 266580, P.~R.~China\\
\textsuperscript{2}Department of Mathematics, Wuyi University,
Jiangmen, Guangdong 529020, P.~R.~China\\[3pt]
\textsuperscript{1}\href{mailto:lvfeng18@gmail.com}{\texttt{lvfeng18@gmail.com}}
\qquad\textsuperscript{2}\href{mailto:xujunf@gmail.com}{\texttt{xujunf@gmail.com}}\\[2pt]
\textsuperscript{*}Corresponding author\par}
\end{center}

\begin{abstract}
In 1900, Hilbert observed that the hypertranscendence of the Riemann
zeta function \(\zeta\) over \(\C(s)\) follows from H\"older's theorem
on the gamma function \(\Gamma\) and the functional equation for \(\zeta\).
We prove that \(\zeta\) and all its derivatives remain algebraically
independent over the field of all meromorphic functions \(a\) on \(\C\)
satisfying \(T(r,a)=o(r\log r)\), where \(T\) denotes the Nevanlinna
characteristic. This extends the theorem of Liao and Yang for \(T(r,a)=o(r)\)
to the full field of small functions of \(\zeta\). The larger field
contains \(\Gamma'/\Gamma\), so \(\Gamma\) is differentially algebraic over it.
For each fixed integer \(k\ge0\), the functions
\(\Gamma^{(k)},\zeta,\zeta',\ldots\) remain algebraically independent over this field.
For a nonzero solution \(y\) of \(y(s+1)=\alpha(s)y(s)\) with a rational
multiplier and a small periodic factor in its gamma product, we prove
that \(y^{(k)}\) can replace \(\Gamma^{(k)}\) precisely when the numerator
and denominator of \(\alpha\) have different degrees.
We study the logarithmic derivative of \(\zeta\)
near the critical line. Our proof combines a spherical area estimate
controlling the variation of rescaled coefficient ratios in the chordal
metric with Selberg's approximation and moment estimates for prime sums.
\end{abstract}

\noindent{\small\textit{2020 Mathematics Subject Classification.}
Primary 30D35, 11M06. Secondary 11M26.\par}
\smallskip
\noindent{\small\textit{Keywords.} Riemann zeta function, hypertranscendence,
small functions, Nevanlinna characteristic, Dirichlet polynomials.\par}

\section{Introduction}

Can the Riemann zeta function \(\zeta\) satisfy a nontrivial polynomial
relation with its derivatives if the coefficients are meromorphic
functions that grow more slowly than \(\zeta\) itself? We prove that the
answer is no when growth is measured by the Nevanlinna characteristic.
For the gamma function \(\Gamma\), the answer is different. Its logarithmic
derivative \(\Gamma'/\Gamma\) belongs to the field of admissible
coefficients, so \(\Gamma\) satisfies a first-order linear differential
equation over this field.

Let \(\mathcal M(\C)\) be the field of meromorphic functions on the complex plane.
We use the standard notation \(T(r,f)=m(r,f)+N(r,f)\) of Nevanlinna theory
\cite{Hayman}. A meromorphic function \(f\) is said to be
\emph{hypertranscendental} over a differential subfield \(K\) of \(\mathcal M(\C)\)
if, for every integer \(m\ge0\), the functions \(f,f',\ldots,f^{(m)}\) are
algebraically independent over \(K\). Otherwise \(f\) is differentially algebraic over \(K\).

H\"older \cite{Holder} proved that the gamma function is hypertranscendental
over \(\C(s)\). In the published text of his 1900 Paris address, Hilbert
\cite[pp.~428--429]{Hilbert} observed that the functional equation of
the Riemann zeta function gives the same conclusion for \(\zeta\).
Ostrowski's theorem \cite[Satz~1]{Ostrowski} gives another proof.
If \(\zeta\) were differentially algebraic over \(\C(s)\), we could clear
denominators and apply this theorem to its absolutely convergent Dirichlet
series in \(\Rea s>1\). The exponents \(\log n\) would then span a
finite-dimensional vector space over \(\mathbb Q\). But unique factorization implies that the
numbers \(\log p\), with \(p\) prime, are linearly independent over \(\mathbb Q\).

Bank and Kaufman
\cite[Theorem~5 and Proposition~8]{BK} extended H\"older's theorem to the field
\[
 \mathcal L_0=\{a\in\mathcal M(\C): T(r,a)=o(r)\}.
\]
Using this result and the functional equation, Liao and Yang
\cite[Theorem~3.3]{LY} proved that \(\zeta\) is hypertranscendental over
\(\mathcal L_0\). Over the same field, Chiang and Feng
\cite[Theorem~1]{CF} proved the algebraic independence of the functions
\(\zeta(s+c_j)\) for distinct complex shifts \(c_j\).
For distinct real shifts, Nagoshi's theorem for Dirichlet series
\cite[Theorem~1.6(2)]{Nagoshi} gives the algebraic independence of these
functions together with all their derivatives.

To make the growth condition precise, recall the estimate of Liao and Yang
\cite[Lemma~2.7]{LY},
\begin{equation}\label{zeta-growth}
 T(r,\zeta)=\frac{r}{\pi}\log r+O(r)\qquad(r\to\infty).
\end{equation}
It follows that the small functions of \(\zeta\), i.e., those satisfying
\(T(r,a)=o(T(r,\zeta))\), form the field
\[
 \K=\{a\in\mathcal M(\C): T(r,a)=o(r\log r)\}.
\]
We take the limit through all positive radii. The same field is obtained if one
allows an exceptional set of finite linear measure. Indeed, for all sufficiently
large \(r\) one can choose \(R\in[r,2r]\) outside that set and use
\(T(r,a)\le T(R,a)\).

\begin{theorem}\label{main}
For every integer \(m\ge0\) and every nonzero polynomial
\(P\in\K[Y_0,\ldots,Y_m]\),
\[
 P\bigl(\zeta,\zeta',\ldots,\zeta^{(m)}\bigr)\not\equiv0.
\]
Thus \(\zeta\) is hypertranscendental over \(\K\).
\end{theorem}

Theorem~\ref{main} extends the result of Liao and Yang to the full field
of small functions of \(\zeta\). Since \(T(r,2^{-s})=r\log 2/\pi\), we have
\(\mathcal L_0\subsetneq\K\). The hypothesis
\(T(r,a)=o(r\log r)\) cannot be relaxed to \(T(r,a)=O(r\log r)\)
for arbitrary meromorphic coefficients. By \eqref{zeta-growth}, the latter
bound would allow \(\zeta\) itself as a coefficient, so the nonzero
polynomial \(P(Y_0)=Y_0-\zeta\) would satisfy \(P(\zeta)\equiv0\).

\begin{corollary}\label{linear}
The Riemann zeta function is hypertranscendental over the field of
meromorphic functions \(a\) satisfying \(T(r,a)=O(r)\).
\end{corollary}

The corollary follows from \(r=o(r\log r)\). It allows all Dirichlet
polynomials as coefficients, since \(T(r,n^{-s})=r\log n/\pi\) for \(n\ge2\).
For Dirichlet polynomial coefficients, Liao and Yang's theorem already suffices.
Indeed, each \(y=n^{-s}\) satisfies \(y'+(\log n)y=0\), so every Dirichlet
polynomial is differentially algebraic over \(\mathcal L_0\). By transitivity
\cite[Theorems~14.2.2 and~14.2.3]{Laine}, a nontrivial algebraic differential
equation for \(\zeta\) with such coefficients would make \(\zeta\)
differentially algebraic over \(\mathcal L_0\).

Pong's work on formal Dirichlet series
\cite[Theorem~5.4 and Example~5.5]{Pong} gives another proof of this special
case. Dirichlet polynomials have finite support and hence belong to Pong's
coefficient ring. Uniqueness of absolutely convergent Dirichlet series in
\(\Rea s>1\) turns any such relation into a formal one, with Pong's
log-derivation corresponding to \(-\mathrm d/\mathrm ds\).

Wang and Yao \cite[Theorems~1 and~3]{WY} proved that \(\Gamma,\zeta\)
and all their derivatives are algebraically independent over \(\C(s)\).
In fact, they proved that \(\Gamma,\Gamma',\ldots\) are algebraically
independent over the field obtained by adjoining all
\(\zeta^{(j)}(s+h)\), \(j,h=0,1,\ldots\), to \(\C(s)\).
L\"u \cite[Remark~1 and Corollary~1]{Lu} proved joint algebraic
independence of the two unshifted families over \(\mathcal L_0\).
This follows by taking \(y=\Gamma\) and \(\alpha(s)=s\) in his result
on \(y(s+1)=\alpha(s)y(s)\), under condition~(c).

What remains of this independence over \(\K\)?
By \cite[eq.~(1.1)]{LY} and \cite[Lemma~15, p.~62]{BK}, respectively,
\[
 T(r,\Gamma)\sim\frac r\pi\log r,\qquad
 T\left(r,\frac{\Gamma'}{\Gamma}\right)=r+o(r).
\]
Thus \(\Gamma\notin\K\), whereas \(\psi=\Gamma'/\Gamma\) belongs to
\(\K\). The equation \(\Gamma'=\psi\Gamma\) precludes joint independence
of the two full families over \(\K\). It also shows that \(\psi\)
is hypertranscendental over \(\mathcal L_0\), since otherwise transitivity
would contradict the theorem of Bank and Kaufman. We can still adjoin
any one derivative of \(\Gamma\) to the family in Theorem~\ref{main}.

\begin{corollary}\label{gamma}
For each fixed integer \(k\ge0\), the functions
\(\Gamma^{(k)},\zeta,\zeta',\ldots\) are algebraically independent over \(\K\).
\end{corollary}

\begin{proof}
First, \(\Gamma\) is transcendental over \(\K\). Suppose that
\(\Gamma^d=\sum_{i=0}^{d-1}a_i\Gamma^i\) with \(d\ge1\) and \(a_i\in\K\).
At regular points we have \(|\Gamma|\le\max\{1,\sum_{i<d}|a_i|\}\).
At a pole of \(\Gamma\) of order \(q\), some \(a_i\) must have a pole
of order at least \((d-i)q\). Combining the estimates for the proximity
and counting functions gives
\[
 T(r,\Gamma)\le\sum_{i=0}^{d-1}T(r,a_i)+O(1)=o(r\log r),
\]
contrary to \(T(r,\Gamma)\sim(r/\pi)\log r\).

By Lemma~\ref{field}, \(\K\) is closed under differentiation. Since
\(\psi=\Gamma'/\Gamma\) belongs to \(\K\), the equation \(\Gamma'=\psi\Gamma\)
makes \(\K(\Gamma)\) a differentially algebraic extension of \(\K\).
By transitivity \cite[Theorems~14.2.2 and~14.2.3]{Laine} and
Theorem~\ref{main}, \(\zeta\) is hypertranscendental over \(\K(\Gamma)\).

To prove the case \(k=0\), fix \(m\ge0\) and let
\(P\in\K[X,Y_0,\ldots,Y_m]\) be a nonzero polynomial.
Collecting like monomials in \(Y_0,\ldots,Y_m\), we write
\[
 P(X,Y_0,\ldots,Y_m)
 =\sum_{\nu} A_\nu(X)Y_0^{\nu_0}\cdots Y_m^{\nu_m},
 \qquad A_\nu(X)\in\K[X],
\]
where the sum is over finitely many distinct tuples
\(\nu=(\nu_0,\ldots,\nu_m)\) of nonnegative integers.
Since \(P\ne0\), at least one coefficient \(A_\nu(X)\) is a nonzero
polynomial in \(X\). For this \(\nu\), we have \(A_\nu(\Gamma)\not\equiv0\)
by the transcendence of \(\Gamma\) over \(\K\). Thus the coefficient
of \(Y_0^{\nu_0}\cdots Y_m^{\nu_m}\) remains nonzero after the substitution
\(X=\Gamma\), so \(P(\Gamma,Y_0,\ldots,Y_m)\) is a nonzero polynomial
over \(\K(\Gamma)\). The hypertranscendence of \(\zeta\) over this field
means that \(\zeta,\zeta',\ldots,\zeta^{(m)}\) are algebraically independent
over it. Hence
\[
 P(\Gamma,\zeta,\ldots,\zeta^{(m)})\not\equiv0.
\]
Since \(m\) and \(P\) were arbitrary, this proves the case \(k=0\).

Finally, put \(b_j=\Gamma^{(j)}/\Gamma\). We have \(b_0=1\) and
\(b_{j+1}=b_j'+\psi b_j\), so \(b_j\in\K\) for every \(j\ge0\).
None of the \(b_j\) vanishes identically, since \(\Gamma\) has poles.
Replacing \(\Gamma\) by \(b_k\Gamma\) preserves algebraic independence.
\end{proof}

For comparison, the same conclusion follows from L\"u \cite[Corollary~1]{Lu} over
\(\mathcal L_0(b_1,b_2,\ldots)\). Indeed, replacing each \(\Gamma^{(j)}\)
with \(j\ge1\) by \(\Gamma^{(j)}/\Gamma\) while retaining \(\Gamma\)
is an invertible rational change of variables. This is a proper subfield
of \(\K\). For instance, if it contained \(2^{-s}\), clearing denominators
would give a nontrivial algebraic differential equation for \(\Gamma\)
over \(\mathcal L_0(2^{-s})\), since \(2^{-s}\notin\mathcal L_0\).
As \(2^{-s}\) is differentially algebraic over \(\mathcal L_0\), transitivity
would then contradict the theorem of Bank and Kaufman.

The restriction to one order is essential, since
\(b_i\Gamma^{(j)}-b_j\Gamma^{(i)}=0\) for \(i\ne j\).
In fact, Corollary~\ref{gamma} determines all polynomial relations over
\(\K\) between the two families. Let \(X_j\) and \(Y_\ell\) stand for
\(\Gamma^{(j)}\) and \(\zeta^{(\ell)}\), respectively. A polynomial
\(P\in\K[X_0,\ldots,X_m,Y_0,\ldots,Y_n]\) vanishes upon evaluation
if and only if
\[
 P(X_0,b_1X_0,\ldots,b_mX_0,Y_0,\ldots,Y_n)=0
\]
as a polynomial in \(X_0,Y_0,\ldots,Y_n\). Indeed, the substitution
preserves the value of \(P\), and the case \(k=0\) excludes any further
relation.

To apply this test, collect the terms of \(P\) that contain the same
monomial in the \(Y_\ell\). If, in any one such group, exactly one
nonzero term has a given total degree in the \(X_j\), its contribution
cannot cancel. Thus \(P\) does not vanish upon evaluation.

For the equation \(y(s+1)=\alpha(s)y(s)\), L\"u
\cite[Remark~1 and Corollary~1]{Lu} imposes conditions on the zeros
and poles of the rational function \(\alpha\) modulo \(\mathbb Z\).
Over \(\K\), we ask when a single prescribed derivative of \(y\) can
replace \(\Gamma^{(k)}\) in Corollary~\ref{gamma}. For solutions with a
small periodic factor, the answer depends only on the degrees of the
numerator and denominator of \(\alpha\).

Write the nonzero rational function \(\alpha\) as
\[
 \alpha(s)=e^c\prod_{\ell=1}^m(s-a_\ell)^{n_\ell},
 \qquad d=\sum_{\ell=1}^m n_\ell ,
\]
where the \(a_\ell\) are distinct and the \(n_\ell\) are nonzero integers.
Thus \(d\) is the degree of the numerator minus that of the denominator.
We allow the empty product. Every nonzero meromorphic solution has the form
\begin{equation}\label{gamma-product}
 y(s)=p(s)e^{cs}\prod_{\ell=1}^m\Gamma(s-a_\ell)^{n_\ell},
 \qquad p(s+1)=p(s).
\end{equation}
Indeed, the quotient of \(y\) by the solution with \(p=1\) is periodic
by the functional equation of \(\Gamma\)
(see also \cite[eqs.~(1.4)--(1.5)]{CFgrowth}).
The condition \(p\in\K\) is independent of the choice of \(c\), since
changing \(c\) multiplies \(p\) by an exponential of characteristic \(O(r)\).

\begin{corollary}\label{degree}
Let \(y\not\equiv0\) be as in \eqref{gamma-product}, with \(p\in\K\).
For each fixed integer \(k\ge0\),
\[
 T(r,y^{(k)})=\frac{|d|}{\pi}r\log r+o(r\log r).
\]
The functions \(y^{(k)},\zeta,\zeta',\ldots\) are algebraically independent
over \(\K\) if and only if \(d\ne0\).
\end{corollary}

\begin{proof}
For fixed \(a\ne0\), the quotient \(\Gamma(s-a)/\Gamma(s)\) has proximity
function \(O(r^{1/2})\) by Chiang and Feng \cite[Corollary~2.5]{CFgrowth},
since \(\Gamma\) has order one. As \(\Gamma\) has no zeros, the quotient
can have only simple poles at \(a,a-1,\ldots\), so its counting function
is \(O(r)\).
Thus the quotient belongs to \(\K\), also when \(a=0\).
It follows from \eqref{gamma-product} that
\[
 y=A_0\Gamma^d,\qquad
 A_0=p(s)e^{cs}\prod_{\ell=1}^m
 \left(\frac{\Gamma(s-a_\ell)}{\Gamma(s)}\right)^{n_\ell}\in\K\setminus\{0\}.
\]
Differentiation and Lemma~\ref{field} give \(y^{(k)}=A_k\Gamma^d\), where
\(A_{k+1}=A_k'+d\psi A_k\in\K\) and \(\psi=\Gamma'/\Gamma\).
If \(d=0\), all derivatives of \(y\) belong to \(\K\), proving both assertions.

Suppose \(d\ne0\). Since \(\Gamma\) is transcendental over \(\K\),
\(y\notin\K\). In particular, \(y\) is not a polynomial, so no \(A_k\)
vanishes identically. Since \(T(r,\Gamma^d)=|d|T(r,\Gamma)+O(1)\)
also for \(d<0\), applying the product inequality to both \(A_k\Gamma^d\)
and \(y^{(k)}/A_k\) gives
\[
 \big|T(r,y^{(k)})-|d|T(r,\Gamma)\big|\le T(r,A_k)+O(1).
\]
This gives the asserted asymptotic. In any nonzero polynomial over \(\K\),
replacing the variable for \(y^{(k)}\) by \(A_kX^d\) sends distinct powers to distinct powers of \(X\).
Multiplication by a suitable power of \(X\) clears any negative exponents.
A relation would therefore contradict Corollary~\ref{gamma} with \(k=0\).
\end{proof}

For example, \(y(s)=\Gamma(s)/\Gamma(s+1/2)\) has multiplier
\(\alpha(s)=s/(s+1/2)\). The zero and pole of \(\alpha\) differ by \(1/2\), so
L\"u \cite[Corollary~1, condition~(a)]{Lu} gives joint algebraic
independence of both families of derivatives over \(\mathcal L_0\).
Here \(d=0\) and \(p=1\), so Corollary~\ref{degree} gives \(y\in\K\).
The hypothesis on \(p\) cannot be dropped. For \(\alpha=1\) we still
have \(d=0\), but the solution \(y(s)=\exp(e^{2\pi i s})\) has infinite
order, since \(\log|y(-ir)|=e^{2\pi r}\).

We now outline the proof of Theorem~\ref{main}. The argument of Liao and
Yang relies on the hypertranscendence of \(\Gamma\), which fails over
\(\K\). We therefore work directly with
\[
 U(s)=-\frac{\zeta'(s)}{\zeta(s)}.
\]

To see the idea, suppose that \(a_1+a_2 U=0\). At two regular points
\(s_1,s_2\) with \(a_2(s_1)a_2(s_2)\ne0\) we have
\[
 \det\begin{pmatrix}1&U(s_1)\\1&U(s_2)\end{pmatrix}
 =U(s_2)-U(s_1)
 =\frac{a_1}{a_2}(s_1)-\frac{a_1}{a_2}(s_2).
\]
For an equation with \(q\) distinct monomials we use \(q\) points at a common
height just to the right of the critical line. After rescaling the derivatives,
we show that the coefficient ratios vary little in the chordal metric
along the segment joining these points, except on a set of heights of
measure \(o(H)\) in \([H,2H]\). For a positive proportion of heights the
determinant of the monomial values stays bounded away from zero.

Voronin \cite[Theorem~2]{Voronin} proved that for each fixed
\(\sigma\in(1/2,1)\) the vectors
\((\zeta(\sigma+it),\ldots,\zeta^{(m)}(\sigma+it))\), \(t\in\mathbb R\),
are dense in \(\C^{m+1}\). Here the points approach the critical line
together. A determinant bound on a set of measure at least \(\kappa H\),
with \(\kappa>0\) fixed, leaves heights satisfying both estimates even
after we discard the exceptional set for the coefficients.

Section~\ref{reduction} reduces the proof to Proposition~\ref{local}.
Lester \cite[p.~1320]{Lester} studied the distribution of \(\zeta'/\zeta\)
along a single vertical line \(\Rea s=1/2+\delta\), where \(\delta\to0\)
and \(\delta\log H\to\infty\) as \(H\to\infty\). In this range we need
to control \(U\) and its derivatives at all \(q\) points simultaneously.
In Section~\ref{approx} we approximate these quantities by prime sums
outside a common exceptional set. In Section~\ref{poly} we estimate the
second and fourth moments of a fixed nonzero homogeneous polynomial in
these sums to obtain the required positive proportion of heights.

\subsection*{Methodology}

We posed the problem and chose the complex-analytic approach.
We used ChatGPT (OpenAI, including GPT-6
for the final revision) to help develop and check proofs in Sections~\ref{reduction}--\ref{poly}.
We also used it to search the literature, check references, prepare Figure 1.
We directed and reviewed this work and take full responsibility for the manuscript.
The proofs require no datasets or computer calculations.

\section{Reduction to a local estimate}\label{reduction}

\subsection{Passage to the logarithmic derivative}

\begin{lemma}\label{field}
The field \(\K\) is closed under differentiation. If \(\zeta\) is
differentially algebraic over \(\K\), then so is \(U\).
\end{lemma}

\begin{proof}
The standard properties of the Nevanlinna characteristic show that \(\K\)
is a field. By Bank and Kaufman \cite[Lemma~7(b)]{BK}, for each
nonconstant \(a\in\K\) we have
\[
 T(r,a')=O(T(2r,a))=o(r\log r).
\]
Thus \(\K\) is a differential field. The same estimate shows that the
field in Corollary~\ref{linear} is also closed under differentiation.

By Laine \cite[Theorem~14.2.2]{Laine}, the meromorphic functions on \(\C\)
that are differentially algebraic over \(\K\) form a differential field.
Consequently, if \(\zeta\) is differentially algebraic over \(\K\), then
so is \(U=-\zeta'/\zeta\), since \(\zeta\not\equiv0\).
\end{proof}

\subsection{Values on a short horizontal segment}

Fix integers \(q\ge1\), \(m\ge0\) and real numbers
\(3/4<w_1<\cdots<w_q<5/4\). Write \(I_H=[H,2H]\), where \(H\to\infty\).
Let \(\delta=\delta(H)>0\) satisfy
\begin{equation}\label{scale}
 \delta\longrightarrow0,\qquad L:=\delta\log H\longrightarrow\infty.
\end{equation}
For \(t\in I_H\) put \(s_t(w)=\tfrac12+it+\delta w\), \(s_j=s_t(w_j)\) and
\begin{equation}\label{X}
 G_t(w)=\delta U(s_t(w)),\qquad
 X_{jk}(t)=G_t^{(k)}(w_j)=\delta^{k+1}U^{(k)}(s_j).
\end{equation}
The last identity explains the powers of \(\delta\) used throughout the proof.
We write \(X_j=(X_{j0},\ldots,X_{jm})\) and regard \(X=(X_1,\ldots,X_q)\) as
a vector in \(\C^d\), where \(d=q(m+1)\). We use the maximum norm \(\norm{\cdot}\)
on vectors and write \(|E|\) for the length of a measurable set \(E\subset\mathbb R\).
We omit heights at which an evaluation point is a pole of \(U\). The constants
in \(O(\cdot)\) and \(\ll\) may depend on the fixed indices and points, but
are independent of \(H\) and \(t\).

\begin{proposition}\label{local}
Let \(Q\) be a fixed nonzero homogeneous polynomial on \(\C^d\) of degree
\(D\ge1\). Under \eqref{scale} there exist constants \(a,R,\kappa>0\),
independent of \(H\), such that for all sufficiently large \(H\),
\begin{equation}\label{good}
 \left|\{t\in I_H:\norm{X(t)}\le R,\ |Q(X(t))|\ge a\}\right|\ge\kappa H .
\end{equation}
\end{proposition}

We prove this proposition in Sections~\ref{approx} and~\ref{poly}. We first
show why a set of length \(\kappa H\) suffices. For an integrable function \(h\)
on \(I_H\) let
\[
 \mean{h}=\frac1H\int_H^{2H}h(t)\,\dd t .
\]
If \(h=h_H\ge0\) and \(\mean{h}=o(1)\), then \(h(t)=o(1)\) uniformly off a set of
length \(o(H)\). Indeed, the set where \(h>\sqrt{\mean{h}}\) has length at most
\(H\sqrt{\mean{h}}\). This observation will be used for finitely many errors at a time.

\subsection{Variation of the coefficient ratios}

For each \(t\in I_H\), the map \(s_t(w)=\tfrac12+it+\delta w\) sends the
real interval \([3/4,5/4]\) onto the horizontal segment
\[
 J_t=s_t([3/4,5/4])
 =\left\{\sigma+it:\ \frac12+\frac{3\delta}{4}\leq\sigma
                 \leq\frac12+\frac{5\delta}{4}\right\}.
\]
This segment has length \(\delta/2\), is centred at \(\tfrac12+\delta+it\)
and contains all the points \(s_j=s_t(w_j)\). With \(\delta\) as in
\eqref{choose}, we shall show that the ratios of the coefficients in
\eqref{rows} vary by \(o(1)\) along \(J_t\) in the chordal metric for all
\(t\in I_H\) outside a set of length \(o(H)\).

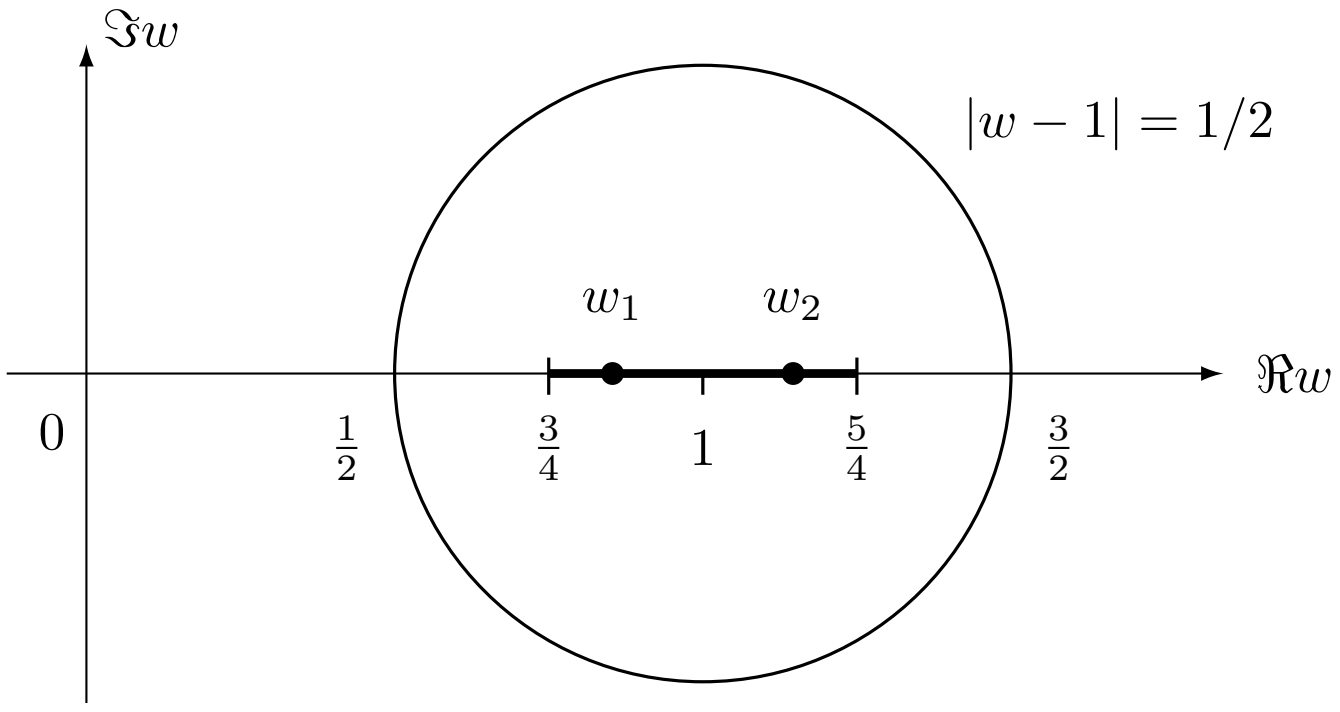
\begin{figure}[H]
\centering
\setlength{\unitlength}{1pt}
\begin{picture}(280,137)
  \linethickness{0.4pt}
  \put(10,66){\vector(1,0){229}}
  \put(25,4){\vector(0,1){124}}
  \put(28,131){\makebox(0,0)[l]{\small \(\Im w\)}}
  \put(245,66){\makebox(0,0)[l]{\small \(\Re w\)}}
  \linethickness{0.6pt}
  \put(141,66){\circle{116}}
  \put(190,113){\makebox(0,0)[l]{\small \(|w-1|=1/2\)}}
  {\linethickness{1.65pt}\put(112,66){\line(1,0){58}}}
  \put(112,69){\line(0,-1){7}}\put(170,69){\line(0,-1){7}}
  \put(141,66){\line(0,-1){4}}
  \put(21,55){\makebox(0,0)[r]{\small \(0\)}}
  \put(74,52){\makebox(0,0){\small \(\tfrac12\)}}
  \put(112,52){\makebox(0,0){\small \(\tfrac34\)}}
  \put(141,52){\makebox(0,0){\small \(1\)}}
  \put(170,52){\makebox(0,0){\small \(\tfrac54\)}}
  \put(208,52){\makebox(0,0){\small \(\tfrac32\)}}
  \put(124,66){\circle*{4.3}}\put(158,66){\circle*{4.3}}
  \put(124,79){\makebox(0,0){\small \(w_1\)}}
  \put(158,79){\makebox(0,0){\small \(w_2\)}}
\end{picture}
\caption{The map \(s_t\) sends the bold interval \([3/4,5/4]\) in the \(w\)-plane onto \(J_t\).}
\label{circle}
\end{figure}

\hyperref[circle]{Figure~\ref*{circle}} shows how the choice of endpoints separates the points
\(w_j\) from the integration circle used in Section~\ref{cauchy-primes}.
Since \(|w_j-1|<1/4\), we have, uniformly in \(H\) and \(j\),
\[
 |w-w_j|\geq |w-1|-|w_j-1|\geq \tfrac14
 \qquad\text{for } |w-1|=\tfrac12.
\]

To measure the variation of a meromorphic function \(f\) along \(J_t\),
we use the spherical length of its image,
\[
 \ell_f(t)=\int_{J_t} f^\#(s)\,|\dd s|,
 \qquad f^\#=\frac{|f'|}{1+|f|^2}.
\]
At poles we define the spherical derivative by \(f^\#=(1/f)^\#\).
The chordal distance
\[
 \chi(z,v)=\frac{|z-v|}{\sqrt{1+|z|^2}\sqrt{1+|v|^2}}
\]
extends to the sphere by \(\chi(z,\infty)=(1+|z|^2)^{-1/2}\) for finite
\(z\) and \(\chi(\infty,\infty)=0\). Since the chord is no longer than
the corresponding arc, the chordal distance between any two values of
\(f\) on \(J_t\) is at most \(\ell_f(t)\).

\begin{lemma}\label{segment}
Let \(f\in\mathcal M(\C)\) be fixed. For \(\lambda\in\C\setminus\{0\}\), possibly
depending on \(H\), we have
\begin{equation}\label{length}
 \mean{\ell_{\lambda f}^{\,2}}\ll_f
 \frac{\delta}{H}\bigl(T(6H,f)+1+\log^+|\lambda|\bigr).
\end{equation}
\end{lemma}

\begin{proof}
The assertion is immediate if \(f\) is constant. We first recall the normalisation of the Ahlfors--Shimizu characteristic.
For a meromorphic function \(g\), put
\[
 S(u,g)=\frac1\pi\iint_{|s|<u}(g^\#(s))^2\,\dd A(s),
 \qquad T_0(r,g)=\int_0^r S(u,g)\,\frac{\dd u}{u},
\]
where \(\dd A\) denotes Euclidean area measure. Since \(g^\#\) is continuous
even at poles, \(S(u,g)=O_g(u^2)\) as \(u\rightarrow0^+\).

Write \(h=\lambda f\). Since \(|J_t|=\delta/2\), Cauchy--Schwarz gives
\[
 \ell_h(t)^2\le\frac{\delta}{2}\int_{J_t}(h^\#)^2\,|\dd s|.
\]
As \(t\) runs through \(I_H\), the segments sweep out a rectangle in
\(|s|<3H\). Since \(S(u,h)\) is nondecreasing,
\[
 S(3H,h)\log 2\le\int_{3H}^{6H} S(u,h)\,\frac{\dd u}{u}
 =T_0(6H,h)-T_0(3H,h).
\]
Integrating the length estimate with respect to \(t\), we obtain
\begin{equation}\label{area}
 \mean{\ell_h^2}
 \le\frac{\pi\delta}{2H}\,S(3H,h)
 \le\frac{\pi\delta}{2H\log 2}\bigl(T_0(6H,h)-T_0(3H,h)\bigr).
\end{equation}

To estimate the difference in \eqref{area}, put
\[
 g=
 \begin{cases}
 h, & h(0)\ne\infty,\\
 1/h, & h(0)=\infty.
 \end{cases}
\]
Then \(g(0)\) is finite and \(T_0(r,g)=T_0(r,h)\), since \(g^\#=h^\#\).
In the second case, write \(h(s)=cs^{-m}(1+O(s))\) near the origin,
where \(m\ge1\) and \(c\ne0\). Jensen's formula gives
\(T(r,1/h)=T(r,h)-\log|c|\). Thus in both cases
\(T(r,g)-T(r,h)\) is independent of \(r\), although it may depend
on \(\lambda\).

By Hayman \cite[p.~13]{Hayman},
\[
 \left|T(r,g)-T_0(r,g)-\log^+|g(0)|\right|\le\tfrac12\log 2.
\]
Applying this estimate to the same \(g\) at \(6H\) and \(3H\) cancels
the term \(\log^+|g(0)|\) upon subtraction. Hence
\[
 \begin{aligned}
 T_0(6H,h)-T_0(3H,h)
 &\le T(6H,g)-T(3H,g)+\log 2\\
 &=T(6H,h)-T(3H,h)+\log 2\\
 &\le T(6H,f)+\log^+|\lambda|+\log 2.
 \end{aligned}
\]
The last inequality follows from \(T(r,\lambda f)\le T(r,f)+\log^+|\lambda|\)
and \(T(3H,h)\ge0\) for large \(H\). Substitution in \eqref{area}
proves \eqref{length} uniformly in \(\lambda\).
\end{proof}

\subsection{Proof of Theorem~\ref{main} assuming Proposition~\ref{local}}

\begin{proof}[Proof of Theorem~\ref{main}]
By Lemma~\ref{field}, it suffices to exclude an identity
\begin{equation}\label{relation}
 \sum_{\nu=1}^q a_\nu(s)M_\nu(U,U',\ldots,U^{(m)})\equiv0,\qquad
 M_\nu(Z)=\prod_{k=0}^m Z_k^{e_{\nu k}},
\end{equation}
where \(a_\nu\in\K\setminus\{0\}\) and the \(M_\nu\) are distinct monomials with
nonnegative integer exponents.
We allow the constant monomial, but at least one monomial must be nonconstant.
For \(q\) separate rows of variables \(Z_j=(Z_{j0},\ldots,Z_{jm})\) put
\begin{equation}\label{det}
 Q(Z_1,\ldots,Z_q)=\det\bigl(M_\nu(Z_j)\bigr)_{1\le j,\nu\le q}.
\end{equation}
Different permutations select different monomials in at least one row.
Since distinct rows use disjoint variables, the terms cannot cancel, so
\(Q\not\equiv0\). The degrees \(d_\nu=\sum_k e_{\nu k}\) may differ.
Multiplying all variables by \(\tau\) multiplies the entire \(\nu\)-th column
by \(\tau^{d_\nu}\). Thus
\[
 Q(\tau Z_1,\ldots,\tau Z_q)=\tau^D Q(Z_1,\ldots,Z_q),
 \qquad D=\sum_{\nu=1}^q d_\nu\ge1,
\]
which proves the homogeneity required in Proposition~\ref{local}.

The scale must satisfy both \eqref{scale} and the smallness condition in
\eqref{length}. Put
\[
 B_H=1+\log H+\max_{\mu,\nu} T(6H,a_\mu/a_\nu),\qquad
 \varepsilon_H=\frac{B_H}{H\log H}.
\]
There are only finitely many ratios, all in \(\K\), so \(\varepsilon_H\to0\).
The choice
\begin{equation}\label{choose}
 L=\min\{\sqrt{\log H},\varepsilon_H^{-1/2}\},\qquad
 \delta=\frac L{\log H}
\end{equation}
gives \eqref{scale} and
\begin{equation}\label{balance}
 \frac{\delta B_H}{H}=L\varepsilon_H\le\sqrt{\varepsilon_H}\longrightarrow0 .
\end{equation}

Fix \(w_j\) as in Proposition~\ref{local}. For each fixed \(H\), omit
the finitely many heights at which some \(a_\nu(s_j)\) is zero or
infinite or some \(s_j\) is a pole of \(U\). Substitution of \eqref{X} into
\eqref{relation} at \(s_j\) gives
\begin{equation}\label{rows}
 \sum_{\nu=1}^q b_\nu(s_j)M_\nu(X_j(t))=0,\qquad
 b_\nu=\delta^{-\omega_\nu}a_\nu,\qquad
 \omega_\nu=\sum_{k=0}^m(k+1)e_{\nu k}.
\end{equation}
The weight \(\omega_\nu\) records the rescaling. For example, \(U^2U''\)
has degree \(3\) and weight \(5\).
For each ratio \(b_\mu/b_\nu\), Lemma~\ref{segment} applies with
\(f=a_\mu/a_\nu\) and \(\lambda=\delta^{\omega_\nu-\omega_\mu}\).
Since \(1/\log H\le\delta<1\) for large \(H\), we have
\[
 \log^+|\lambda|
 =\max\{\omega_\mu-\omega_\nu,0\}\log(1/\delta)
 \ll\log\log H .
\]
Thus \eqref{length} and \eqref{balance} show that all the corresponding
mean square lengths tend to zero. Outside a set
of length \(o(H)\), we therefore have, uniformly in \(\mu,\nu,j\),
\[
 \chi\left(\frac{b_\mu}{b_\nu}(s_j),\frac{b_\mu}{b_\nu}(s_1)\right)=o(1).
\]

For each remaining \(t\), choose \(\nu_0\) with
\(|b_{\nu_0}(s_1)|=\max_\nu |b_\nu(s_1)|\). Use this index in every row and put
\[
 c_{j\nu}=\frac{b_\nu(s_j)}{b_{\nu_0}(s_j)},\qquad
 c_\nu=\frac{b_\nu(s_1)}{b_{\nu_0}(s_1)},\qquad c=(c_1,\ldots,c_q)^{\mathsf T}.
\]
We have \(\norm{c}=1\) since \(|c_\nu|\le1\) and \(c_{\nu_0}=1\).
The chordal estimate holds for all ordered pairs outside the same
exceptional set. We may therefore use the pair \((\nu,\nu_0)\) even
though \(\nu_0\) depends on \(t\). The values of \(b_\nu/b_{\nu_0}\) at
\(s_j\) and \(s_1\) are precisely \(c_{j\nu}\) and \(c_\nu\), so
\(\max_{j,\nu}\chi(c_{j\nu},c_\nu)=o(1)\).
Since \(\chi(z,v)\ge1/\sqrt{10}\) whenever \(|z|\le1\) and \(|v|\ge2\),
we have \(|c_{j\nu}|<2\) for large \(H\). The definition of \(\chi\) now gives
\begin{equation}\label{flat}
 \max_{j,\nu}|c_{j\nu}-c_\nu|
 \le\sqrt{10}\max_{j,\nu}\chi(c_{j\nu},c_\nu)=o(1).
\end{equation}

By \eqref{good} we can choose \(t=t_H\) for which \eqref{flat} holds,
\(\norm{X(t)}\le R\), and \(|Q(X(t))|\ge a\). Indeed, the excluded lengths
total \(o(H)\), whereas the set in \eqref{good} has length at least \(\kappa H\).
At this height the matrix \(A=(M_\nu(X_j(t)))_{j,\nu}\) has bounded entries and
\(|\det A|\ge a\). Its inverse has uniformly bounded entries by the cofactor formula.
Dividing \eqref{rows} by \(b_{\nu_0}(s_j)\) and using \eqref{flat} gives
\[
 (Ac)_j=\sum_{\nu=1}^q A_{j\nu}(c_\nu-c_{j\nu})=o(1)
 \qquad(1\le j\le q).
\]
Thus \(1=\norm{c}=\norm{A^{-1}Ac}=o(1)\), a contradiction.
\end{proof}

\begin{remark}
The scale of the segment is governed by
\eqref{scale} and \eqref{balance}. For \(T(r,a_\nu)=O(r)\) one may simply take
\(\delta=(\log H)^{-1/2}\). For general small functions the choice in
\eqref{choose} allows \(L\) to tend to infinity as slowly as the coefficients require.
\end{remark}

\section{Simultaneous approximation by finite sums over primes}\label{approx}

We retain the notation of \eqref{scale} and \eqref{X}. In particular,
\(\delta\) may be any function of \(H\) satisfying \eqref{scale}. For
\(\Rea s>1\), logarithmic differentiation of the Euler product gives
\[
 U(s)=\sum_p\frac{(\log p)p^{-s}}{1-p^{-s}}
     =\sum_{n\ge2}\Lambda(n)n^{-s},
\]
where \(p\) always denotes a prime, \(\Lambda(p^a)=\log p\) for \(a\ge1\),
and \(\Lambda(n)=0\) otherwise. Our points \(s_j\) lie outside the half-plane
of absolute convergence. We use a smoothed finite sum on a circle enclosing
the \(s_j\). Cauchy's formula then treats all the derivatives at once.

\subsection{Two elementary estimates}

\begin{lemma}\label{mean}
Let \(P(t)=\sum_{n\le N}d_n n^{-it}\). Uniformly in \(T\in\mathbb R\),
\begin{equation}\label{mean-square}
 \frac1H\int_T^{T+H}|P(t)|^2\,\dd t
 =\bigl(1+O(N^2/H)\bigr)\sum_{n\le N}|d_n|^2.
\end{equation}
\end{lemma}

\begin{proof}
The classical mean-value theorem of Montgomery and Vaughan gives
\eqref{mean-square} with \(N^2/H\) replaced by \(N/H\)
(see Titchmarsh \cite[p.~175, eq.~(7.20.1)]{Titchmarsh}).
To pass from \([0,H]\) to \([T,T+H]\), replace \(d_n\) by \(d_n n^{-iT}\),
which leaves \(|d_n|\) unchanged. We use \eqref{mean-square} only for
\(N=H^{o(1)}\), a condition preserved under taking fixed powers of \(P\).
Thus \(N^2/H=o(1)\), and the following elementary argument suffices.

The diagonal terms give the sum of squares. For \(1\le b<a\le N\) we have
\(\log(a/b)=\int_b^a\dd u/u\ge1/N\), whence
\[
 \left|\frac1H\int_T^{T+H}(a/b)^{-it}\,\dd t\right|
 \le\frac{2}{H\log(a/b)}\le\frac{2N}{H}.
\]
The off-diagonal contribution is bounded by
\((2N/H)(\sum_n|d_n|)^2\le(2N^2/H)\sum_n|d_n|^2\).
\end{proof}

We shall also use the following classical estimates (see Apostol
\cite[Theorems~4.9 and~4.10]{Apostol} or Montgomery and Vaughan
\cite[Theorem~2.7(a), (b)]{Montgomery}).

\begin{lemma}\label{mertens}
For \(y\ge2\) one has
\begin{equation}\label{prime-average}
 \sum_{n\le y}\frac{\Lambda(n)}n=\log y+O(1),\qquad
 \sum_{p\le y}\frac{\log p}p=\log y+O(1).
\end{equation}
\end{lemma}

\subsection{Selberg's approximation}

\begin{lemma}[Selberg's approximation]\label{selberg}
Let \(u\ge2\) and \(2\le x\le u^2\). For positive integers \(n\) put
\[
 \theta_x(n)=
 \begin{cases}
  1,&n\le x,\\[2pt]
  \dfrac{\log^2(x^3/n)-2\log^2(x^2/n)}{2\log^2 x},&x<n\le x^2,\\[7pt]
  \dfrac{\log^2(x^3/n)}{2\log^2 x},&x^2<n\le x^3,\\[6pt]
  0,&n>x^3.
 \end{cases}
\]
Write \(D_x(s)=\sum_{n\le x^3}\Lambda(n)\theta_x(n)n^{-s}\) and set
\begin{equation}\label{sigmax}
 \sigma_{x,u}=\frac12+2\max\left\{\frac2{\log x},\
                         \max_{\rho}\left(\beta-\frac12\right)\right\},
\end{equation}
where the inner maximum runs over the nontrivial zeros
\(\rho=\beta+i\gamma\) of \(\zeta\) satisfying
\[
 |u-\gamma|\le \frac{x^{3|\beta-1/2|}}{\log x}.
\]
If there are no such zeros, omit the inner maximum, so that
\(\sigma_{x,u}=1/2+4/\log x\). Uniformly for \(\sigma_{x,u}\le\sigma\le2\),
\begin{equation}\label{formula}
 |U(\sigma+iu)-D_x(\sigma+iu)|
 \ll x^{-(\sigma-1/2)/2}
       \bigl(|D_x(\sigma_{x,u}+iu)|+\log u\bigr).
\end{equation}
\end{lemma}

\noindent
We use Selberg's approximation \cite{Selberg} in the form given by
Lester \cite[pp.~1323--1324, (3.1)--(3.2)]{Lester}. Our \(u\) and
\(\theta_x(n)\) are his \(t\) and \(w_x(n)\), respectively. In particular,
\(0\le\theta_x(n)\le1\), and both middle expressions give \(1/2\) at
\(n=x^2\).

In our notation, Lester's formula~(3.2) reads
\[
 \begin{aligned}
 U(\sigma+iu)
 ={}&D_x(\sigma+iu)\\
 &+O\bigl(x^{-(\sigma-1/2)/2}|D_x(\sigma_{x,u}+iu)|\bigr)\\
 &+O\bigl(x^{-(\sigma-1/2)/2}\log u\bigr).
 \end{aligned}
\]
Subtracting \(D_x(\sigma+iu)\) from both sides and applying the triangle
inequality gives \eqref{formula}.

The farther a zero lies from the critical line, the longer the interval of
heights \(u\) for which it enters the maximum in \eqref{sigmax}.
The polynomial in the error term of \eqref{formula} is evaluated at
\(\sigma_{x,u}+iu\). Since this real part varies with \(u\), we shall
bound the polynomial uniformly over a fixed interval of real parts.

\subsection{A common exceptional set for a family of circles}

We use the following estimate of Lester \cite[p.~1324, Lemma~3.2]{Lester}
with \(\varepsilon=1/4\). For \(10\le x\le T^{1/12}\) and
\(1/2+4/\log x\le\sigma\le2\), we have
\begin{equation}\label{lester-bound}
 \bigl|\{u\in[2,T]:\sigma_{x,u}>\sigma\}\bigr|
 \ll T^{1-(\sigma-1/2)/4}\frac{\log T}{\log x}.
\end{equation}

From now on set
\begin{equation}\label{cutoff}
 x=H^{1/\sqrt L},\qquad \sigma_0=\tfrac12+\delta/3 .
\end{equation}
Then \(x\to\infty\), \(x^3=H^{o(1)}\), and
\[
 \delta\log x=\sqrt L,\qquad \delta(\log x)^2=\log H.
\]
The first identity makes the factor in \eqref{formula} small. The second
will control the variation of \(D_x\) as the real part of its argument changes.
We need \eqref{formula} along the entire image of the circle
\(\mathcal C=\{w:|w-1|=1/2\}\) under \(s_t\). We therefore put
\[
\mathcal B_H=\{t\in I_H:\sigma_{x,u}\le\sigma_0
          \text{ for every }u\text{ with }|u-t|\le\delta\}.
\]
The image of the closed disc only requires \(|u-t|\le\delta/2\).
Using \(\delta\) leaves room to enlarge the disc. For instance,
\(|w-1|\le2/3\) still gives \(|\Ima s_t(w)-t|\le2\delta/3<\delta\)
and \(\Rea s_t(w)\ge\sigma_0\).
\begin{lemma}\label{discs}
We have
\begin{equation}\label{exception}
 \frac{|I_H\setminus\mathcal B_H|}{H}\ll \sqrt L\,e^{-L/12}=o(1).
\end{equation}
For each \(t\in\mathcal B_H\), the function \(G_t(w)\) is holomorphic in a
neighbourhood of \(|w-1|\le1/2\).
\end{lemma}

\begin{proof}
Let \(E=\{u\in[2,3H]:\sigma_{x,u}>\sigma_0\}\).
Since \(\delta\log x=\sqrt L\to\infty\) and \(x=H^{1/\sqrt L}\),
for large \(H\) we have \(1/2+4/\log x<\sigma_0\le2\) and
\(10\le x\le(3H)^{1/12}\). Applying \eqref{lester-bound} with
\(T=3H\) and \(\sigma=\sigma_0\) gives
\[
 |E|\ll (3H)^{1-\delta/12}\frac{\log(3H)}{\log x}
 \ll H\sqrt L\,e^{-L/12},
\]
where we used \(\delta\log H=L\).

We now show that it suffices to test the two endpoints of
\([t-\delta,t+\delta]\). For \(t\in I_H\) and large \(H\), this interval
lies in \([2,3H]\). If \(t\notin\mathcal B_H\), it therefore contains a
point \(u\in E\). By \eqref{sigmax}, there is a zero \(\rho=\beta+i\gamma\) with
\[
 \eta:=\beta-\tfrac12>\delta/6,\qquad
 |u-\gamma|\le r_\rho:=\frac{x^{3\eta}}{\log x}.
\]
The key observation is that
\[
 \frac{r_\rho}{\delta}>
 \frac{x^{\delta/2}}{\delta\log x}
 =\frac{e^{\sqrt L/2}}{\sqrt L}\longrightarrow\infty.
\]
The intervals \([\gamma-r_\rho,\gamma+r_\rho]\) and \([t-\delta,t+\delta]\)
both contain \(u\). Since \(r_\rho>\delta\), the first contains at least
one endpoint \(v\) of the second. The same zero then gives
\(\sigma_{x,v}\ge1/2+2\eta>\sigma_0\), so \(v\in E\). Conversely, if either
endpoint belongs to \(E\), then \(t\notin\mathcal B_H\) by definition. Hence
\[
 I_H\setminus\mathcal B_H
 =I_H\cap\bigl((E-\delta)\cup(E+\delta)\bigr).
\]
By translation invariance of length, \(|I_H\setminus\mathcal B_H|\le2|E|\),
which proves \eqref{exception}.

Fix \(t\in\mathcal B_H\). A zero \(\beta+i\gamma\) of $\zeta$ in the image of
\(|w-1|\le1/2\) would satisfy \(|\gamma-t|\le\delta/2\) and
\(\beta-1/2\ge\delta/2\). Taking \(u=\gamma\) gives both
\(|u-t|\le\delta\) and \(|u-\gamma|=0\). Thus this \(u\) is covered by the
definition of \(\mathcal B_H\), and the zero enters the maximum in \eqref{sigmax}.
Consequently,
\[
 \sigma_0\ge\sigma_{x,\gamma}\ge\tfrac12+2(\beta-\tfrac12)
 \ge\tfrac12+\delta>\sigma_0,
\]
a contradiction. The imaginary part is at least \(H-\delta/2>0\), so the image also
avoids the pole at \(s=1\). Since \(\zeta\) is holomorphic and nonzero on the
compact image of the closed disc, it remains so in a neighbourhood of
that image. Hence \(G_t\) is holomorphic in a neighbourhood of
\(|w-1|\le 1/2\).
\end{proof}

\subsection{Cauchy's formula and the prime sums}\label{cauchy-primes}

As \hyperref[circle]{Figure~\ref*{circle} on page~\pageref*{circle}} shows, \(|w-w_j|\geq 1/4\)
for every \(w\in\mathcal C\) and every \(j\). We use this uniform bound
below to estimate derivatives by Cauchy's integral formula.

Put \(u_n=\delta\log n\). Define \(v_p=\bigl((v_p)_{jk}\bigr)_{j,k}\in\C^d\) and \(Y(t)\) by
\begin{equation}\label{Y}
 (v_p)_{jk}=\frac{\delta\log p}{\sqrt p}\,\theta_x(p)(-u_p)^k e^{-w_j u_p},
 \qquad Y(t)=\sum_{p\le x^3} v_p p^{-it}.
\end{equation}

\begin{proposition}\label{approximation}
There exist measurable sets \(E_H\subset I_H\) such that
\begin{equation}\label{replacement}
 |E_H|=o(H),\qquad
 \sup_{t\in I_H\setminus E_H}\norm{X(t)-Y(t)}=o(1).
\end{equation}
\end{proposition}

\begin{proof}
For \(t\in\mathcal B_H\), put
\[
 F_t(w)=G_t(w)-\delta D_x(s_t(w)).
\]
For \(w\in\mathcal C\), write \(s_t(w)=\sigma+iu\), where
\(\sigma=1/2+\delta\Rea w\) and \(u=t+\delta\Ima w\).
Since \(|u-t|\le\delta/2\), for large \(H\) we have \(u\ge2,\ 2\le x\le u^2\) and
\[
 \sigma_{x,u}\le\sigma_0<\tfrac12+\delta/2\le\sigma\le\tfrac12+3\delta/2\le2.
\]
Thus \(x^{-(\sigma-1/2)/2}\le e^{-\sqrt L/4}\), and Lemma~\ref{selberg} gives
\begin{equation}\label{error}
 |F_t(w)|\ll \delta e^{-\sqrt L/4}
       \left(|D_x(\sigma_{x,u}+iu)|+\log H\right).
\end{equation}

Since \(\sigma_{x,u}\) varies with \(u\), we first estimate \(D_x\) on
the fixed interval \(J=[1/2,\sigma_0]\). The notation \(D_x^{(h)}\)
denotes differentiation with respect to the complex variable \(s\).
At fixed \(u\) this agrees with differentiation in the real direction,
\[
 D_x^{(h)}(v+iu)=\frac{\partial^h}{\partial v^h}D_x(v+iu)
 =\sum_{n\le x^3}\Lambda(n)\theta_x(n)(-\log n)^h n^{-v-iu}
 \qquad(h=0,1).
\]
Fix \(w\in\mathcal C\) and write \(\tau=\delta\Ima w\), so \(u=t+\tau\).
The average on the left below is over all \(t\in I_H\).
Changing variables translates the interval by \(\tau\). Since
Lemma~\ref{mean} is uniform in the starting point and \(x^6/H=o(1)\),
for each fixed \(v\in J\) we have
\[
 \begin{aligned}
 \mean{|D_x^{(h)}(v+iu)|^2}
 &=\frac1H\int_{H+\tau}^{2H+\tau}|D_x^{(h)}(v+iu)|^2\,\dd u\\
 &\ll\sum_{n\le x^3}\frac{\Lambda(n)^2(\log n)^{2h}}{n}
 \ll(\log x)^{2h+2}.
 \end{aligned}
\]
The last step uses \(\Lambda(n)^2\le\Lambda(n)\log n\),
\(\log n\le3\log x\) and Lemma~\ref{mertens}. By Cauchy--Schwarz,
the mean absolute values for \(h=0,1\) are bounded respectively by
\(C_0\log x\) and \(C_1(\log x)^2\), with constants independent of \(v,w,H\).
Integrating \(D'_x\) along a horizontal segment before taking the
supremum and the average gives
\begin{align*}
 \mean{\sup_{v\in J}|D_x(v+iu)|}
 &\le\mean{|D_x(\tfrac12+iu)|}
       +\int_J\mean{|D'_x(v+iu)|}\,\dd v\\
 &\le C_0\log x+\tfrac{\delta}{3}C_1(\log x)^2\ll\log H .
\end{align*}
Here \(|J|=\delta/3\), \(\delta(\log x)^2=\log H\) and
\(\log x=\log H/\sqrt L\). On \(\mathcal B_H\) the real part
\(\sigma_{x,u}\) lies in \(J\). Thus \eqref{error} and Fubini's theorem yield
\begin{equation}\label{contour}
 \frac1H\int_{\mathcal B_H}\int_{\mathcal C}|F_t(w)|\,|\dd w|\,\dd t
 \ll L e^{-\sqrt L/4}=o(1).
\end{equation}
By Lemma~\ref{discs}, Cauchy's formula applies to \(F_t\) and gives
\[
 |F_t^{(k)}(w_j)|\le
 \frac{k!\,4^{k+1}}{2\pi}\int_{\mathcal C}|F_t(w)|\,|\dd w|.
\]
Integrating over \(\mathcal B_H\) and using \eqref{contour}, we obtain
\[
 \frac1H\int_{\mathcal B_H}|F_t^{(k)}(w_j)|\,\dd t
 \ll_k L e^{-\sqrt L/4}.
\]\par

It remains to estimate the higher prime powers. Differentiating
\(\delta D_x(s_t(w))\) \(k\) times in \(w\) multiplies the \(n\)-th
term by \((-u_n)^k\). At \(w_j\) the prime terms give \(Y_{jk}(t)\), so
\[
 X_{jk}(t)-Y_{jk}(t)=F_t^{(k)}(w_j)+R_{jk}(t),
\]
where, since \(\Lambda(p^a)=\log p\),
\[
 R_{jk}(t)=\delta\sum_{\substack{p^a\le x^3\\a\ge2}}
 \frac{\log p}{p^{a/2}}\,\theta_x(p^a)(-u_{p^a})^k
 e^{-w_j u_{p^a}}(p^a)^{-it}.
\]
As \(u_{p^a}=a\delta\log p>0\) and \(w_j>0\), the factor
\(\theta_x(p^a)e^{-w_j u_{p^a}}\) has modulus at most one.
The coefficient of \((p^a)^{-it}\) therefore has modulus at most
\(\delta^{k+1}a^k(\log p)^{k+1}p^{-a/2}\).
Since \(v^ke^{-w_jv}\ll_k e^{-3v/8}\) for \(v\ge0\), taking absolute values gives
\[
 |R_{jk}(t)|\ll_k\delta\sum_p(\log p)\sum_{a\ge2}p^{-a(1/2+3\delta/8)}
 \ll_k\delta\sum_p\frac{\log p}{p^{1+3\delta/4}}\ll_k 1.
\]
For the last step, partial summation in the second estimate of
\eqref{prime-average} gives \(\sum_p(\log p)p^{-1-\eta}\ll 1/\eta\) for
\(0<\eta\le1\). To obtain a bound tending to zero, we now take a mean
square. Distinct prime powers give distinct integers, so Lemma~\ref{mean} gives
\[
 \mean{|R_{jk}|^2}\ll\delta^{2k+2}
 \sum_p(\log p)^{2k+2}\sum_{a\ge2}\frac{a^{2k}}{p^a}
 \ll_k\delta^{2k+2}=o(1).
\]
Indeed, for every \(p\ge2\),
\[
 \sum_{a\ge2}\frac{a^{2k}}{p^a}
 \le\frac1{p^2}\sum_{a\ge2}\frac{a^{2k}}{2^{a-2}}=\frac{C_k}{p^2},
\]
where \(C_k<\infty\) depends only on \(k\), and
\(\sum_p(\log p)^{2k+2}/p^2<\infty\).
By Cauchy--Schwarz, \(\mean{|R_{jk}|}\ll_k\delta^{k+1}\le\delta\).
Combining the two estimates and summing over the \(q(m+1)\) pairs
\((j,k)\), we obtain
\[
 \frac1H\int_{\mathcal B_H}\norm{X(t)-Y(t)}\,\dd t
 \ll_{q,m} L e^{-\sqrt L/4}+\delta=:\eta_H=o(1).
\]

To pass from this mean estimate to a uniform estimate, put
\[
 A_H=\left\{t\in\mathcal B_H:\norm{X(t)-Y(t)}>\sqrt{\eta_H}\right\}.
\]
Then
\[
 \begin{aligned}
 \sqrt{\eta_H}\,|A_H|
 &\le \int_{A_H}\norm{X(t)-Y(t)}\,\dd t\\
 &\le \int_{\mathcal B_H}\norm{X(t)-Y(t)}\,\dd t\\
 &\ll_{q,m} H\eta_H.
 \end{aligned}
\]
Hence \(|A_H|\ll_{q,m}H\sqrt{\eta_H}=o(H)\). Set
\[
 E_H=(I_H\setminus\mathcal B_H)\cup A_H.
\]
By \eqref{exception},
\[
 \frac{|E_H|}{H}\ll_{q,m}\sqrt L\,e^{-L/12}+\sqrt{\eta_H}=o(1).
\]
Moreover, \(I_H\setminus E_H=\mathcal B_H\setminus A_H\), so the definition
of \(A_H\) gives
\[
 \sup_{t\in I_H\setminus E_H}\norm{X(t)-Y(t)}
 \le\sqrt{\eta_H}=o(1).
\]
This proves \eqref{replacement}.
\end{proof}

\section{Polynomial values of the prime sums}\label{poly}

In this section all sums over primes are restricted to \(p\le x^3\)
unless otherwise indicated. We first prove a lower bound for linear
combinations of the coordinates of \(Y\). The crucial step is to pass from
linear forms to the determinant \eqref{det} without losing this lower bound
when equal frequencies are collected.

\subsection{The limiting Gram matrix}

Write \(v^*\) for the conjugate transpose of a column vector \(v\), and set
\[
 C_H=\sum_p v_pv_p^*.
\]
For \(b\in\C^d\), the quadratic form \(b^*C_Hb=\sum_p|b^*v_p|^2\)
is the main term in the mean square of \(b^*Y\) by Lemma~\ref{mean}.

\begin{lemma}\label{gram}
The matrices \(C_H\) converge to the positive definite matrix \(C\) with entries
\begin{equation}\label{gram-entry}
 \begin{aligned}
 C_{(j,k),(\ell,h)}
 &=(-1)^{k+h}\int_0^\infty u^{k+h+1}e^{-(w_j+w_\ell)u}\,\dd u\\
 &=\frac{(-1)^{k+h}(k+h+1)!}{(w_j+w_\ell)^{k+h+2}} .
 \end{aligned}
\end{equation}
\end{lemma}

\begin{proof}
Fix two indices \((j,k)\) and \((\ell,h)\), and put
\(F(u)=u^{k+h+1}e^{-(w_j+w_\ell)u}\). By \eqref{Y},
\[
 (C_H)_{(j,k),(\ell,h)}
 =(-1)^{k+h}\delta\sum_{p\le x^3}\frac{\log p}{p}
 F(\delta\log p)\theta_x(p)^2.
\]
To pass from the prime sum to an integral, we use \eqref{prime-average} in the form
\[
 B_\delta(v)=\delta\sum_{p\le e^{v/\delta}}\frac{\log p}{p}
 =v+O(\delta)\qquad(v\ge0),
\]
where the sum includes all primes up to \(e^{v/\delta}\). The estimate is uniform
even for \(0\le v<\delta\log2\), when the sum is empty.

Put \(V=\delta\log x=\sqrt L\). For \(p\le x\) we have \(\theta_x(p)=1\).
Writing \(F(u_p)=F(V)-\int_{u_p}^V F'(u)\,\dd u\) and summing over
these primes gives the partial summation formula
\begin{align*}
 \delta\sum_{p\le x}\frac{\log p}{p}F(\delta\log p)
 &=F(V)B_\delta(V)-\int_0^V B_\delta(u)F'(u)\,\dd u\\
 &=VF(V)-\int_0^V uF'(u)\,\dd u\\
 &\quad+O\left(\delta\left[|F(V)|+\int_0^V|F'(u)|\,\dd u\right]\right)\\
 &=\int_0^V F(u)\,\dd u+O(\delta).
\end{align*}
The last step uses integration by parts. Since \(F\) is bounded and \(F'\)
is absolutely integrable, the error bound is uniform in \(V\). For the
remaining terms, \(F\ge0\) and \(0\le\theta_x\le1\) give
\begin{align*}
 0\le\delta\sum_{x<p\le x^3}\frac{\log p}{p}F(\delta\log p)\theta_x(p)^2
 &\le\delta\sum_{p>x}\frac{\log p}{p}F(\delta\log p)\\
 &=\int_V^\infty F(u)\,\dd u+O(\delta)=o(1).
\end{align*}
To evaluate the sum over all \(p>x\), we fix \(\delta>0\), apply the
estimate up to \(X>x\), subtract the sum up to \(x\) and let \(X\to\infty\).
Now \(V\to\infty\) and \(\delta\to0\) as \(H\to\infty\), giving \eqref{gram-entry}.

It remains to prove that \(C\) is positive definite. For
\(\xi=(\xi_{jk})\in\C^d\), put
\[
 P_j(u)=\sum_{k=0}^m\xi_{jk}(-u)^k \qquad(1\le j\le q).
\]
Expanding the quadratic form and using \eqref{gram-entry}, we obtain
\[
 \xi^*C\xi=\int_0^\infty
 \left|\sum_{j=1}^q P_j(u)e^{-w_ju}\right|^2 u\,\dd u\ge0.
\]
If the integral vanishes, continuity gives
\[
 \sum_{j=1}^q P_j(u)e^{-w_ju}=0\qquad(u>0).
\]
Multiplying by \(e^{w_1u}\), we obtain
\[
 P_1(u)=-\sum_{j=2}^q P_j(u)e^{-(w_j-w_1)u}.
\]
Since \(w_j>w_1\) for \(j\ge2\), each term on the right tends to zero
as \(u\to\infty\). Thus the polynomial \(P_1\) tends to zero and must
vanish identically. Repeating the argument gives
\(P_1\equiv\cdots\equiv P_q\equiv0\). Hence every coefficient \(\xi_{jk}\)
is zero, so \(C\) is positive definite.
\end{proof}

For example, with \(m=0,\ q=2\), the determinant for the monomials
\(1,Z_0\) is \(Y_{20}-Y_{10}\). By Lemmas~\ref{mean} and~\ref{gram},
\[
 \mean{|Y_{20}-Y_{10}|^2}\longrightarrow
 \int_0^\infty |e^{-w_2u}-e^{-w_1u}|^2u\,\dd u>0 .
\]
This is the scaled version of the two-point calculation in the introduction.

\subsection{A coefficient bound for homogeneous polynomials}

In a product of two sums \(\sum_p a_p p^{-it}\) and \(\sum_p b_p p^{-it}\),
the coefficient of \((pr)^{-it}\) for distinct primes \(p,r\) is
\(a_p b_r+a_r b_p\), which can vanish. The next lemma controls the sum of
squares \emph{after} all such terms have been collected.

\begin{lemma}\label{coefficients}
Let \(Q\) be as in Proposition~\ref{local}, and write
\begin{equation}\label{expansion}
 Q(Y(t))=\sum_{n\le x^{3D}} A_n n^{-it}.
\end{equation}
There are constants \(c_Q,C_Q>0\) independent of \(H\) such that, for large \(H\),
\[
 c_Q\le\sum_n|A_n|^2\le C_Q .
\]
\end{lemma}

\begin{proof}
Introduce a separate indeterminate \(z_p\) for each prime \(p\le x^3\).
As an identity of polynomials,
\begin{equation}\label{formal}
 Q\left(\sum_p v_p z_p\right)=
       \sum_{|\alpha|=D} A_\alpha z^\alpha,\qquad
 z^\alpha=\prod_p z_p^{\alpha_p},\quad |\alpha|=\sum_p\alpha_p .
\end{equation}
By unique factorization, distinct multi-indices \(\alpha\) give distinct
integers \(n=\prod_p p^{\alpha_p}\). Hence substitution of \(z_p=p^{-it}\)
shows that
\begin{equation}\label{squares}
 \sum_n|A_n|^2=\sum_{|\alpha|=D}|A_\alpha|^2.
\end{equation}

For the lower bound, choose \(z^0\in\C^d\) with \(Q(z^0)\ne0\).
We seek numbers \(\lambda_p\) with \(\sum_p v_p\lambda_p=z^0\)
and \(\sum_p|\lambda_p|^2\) bounded independently of the number of primes.
Put \(\lambda_p=v_p^*b\). We shall substitute \(z_p=\lambda_p\) in the
polynomial identity \eqref{formal} to estimate its coefficients.
These indeterminates can take arbitrary complex values independently.
We need neither \(|\lambda_p|=1\) nor a common \(t\) with \(\lambda_p=p^{-it}\).
Since \(\sum_p v_p\lambda_p=(\sum_p v_pv_p^*)b\), the first condition becomes
\(C_H b=z^0\).
By Lemma~\ref{gram}, \(C_H^{-1}\) exists for large \(H\) and converges to
\(C^{-1}\). Taking \(b=C_H^{-1}z^0\) gives
\begin{equation}\label{test}
 \sum_p v_p\lambda_p=z^0,\qquad
 \sum_p|\lambda_p|^2=b^*C_H b=(z^0)^*C_H^{-1}z^0\le B
\end{equation}
for a fixed \(B>0\). Evaluate \eqref{formal} at \(z_p=\lambda_p\).
Cauchy--Schwarz and the multinomial theorem give
\begin{align*}
 |Q(z^0)|^2
 &\le\left(\sum_{|\alpha|=D}|A_\alpha|^2\right)
       \sum_{|\alpha|=D}\prod_p|\lambda_p|^{2\alpha_p}\\
 &\le\left(\sum_{|\alpha|=D}|A_\alpha|^2\right)
          \left(\sum_p|\lambda_p|^2\right)^D .
\end{align*}
In the last step each multinomial coefficient is at least one.
By \eqref{squares} and \eqref{test} the required lower bound is
\(|Q(z^0)|^2/B^D\).

For the upper bound, first consider a single monomial
\(Y_{i_1}\cdots Y_{i_D}\), where each \(i_a\) is a coordinate pair \((j,k)\).
Write \(Y_{i_1}\cdots Y_{i_D}=\sum_n B_n n^{-it}\).
For each \(n\), at most \(D!\) ordered tuples of primes have product \(n\).
Applying Cauchy--Schwarz to the sum defining \(B_n\) and then summing
over \(n\), we obtain
\[
 \sum_n|B_n|^2
 \le D!\sum_{p_1,\ldots,p_D}\prod_{a=1}^D |(v_{p_a})_{i_a}|^2
 =D!\prod_{a=1}^D\sum_p |(v_p)_{i_a}|^2=O(1).
\]
Each factor on the right is a diagonal entry of \(C_H\).
Summing over the fixed monomials of \(Q\) and applying Cauchy--Schwarz
once more proves the upper bound.
\end{proof}

\subsection{Completion of the proof}

\begin{proof}[Proof of Proposition~\ref{local}]
Apply \eqref{mean-square} to the expansion \eqref{expansion} and use
Lemma~\ref{coefficients}. Repeat the argument with \(Q^2\) in place of \(Q\).
The latter polynomial has degree \(2D\), so the longer Dirichlet
polynomial has length at most \(x^{6D}\). As \(D\) is fixed, the relative
error in \eqref{mean-square} is \(O(x^{12D}/H)=O(H^{-1+12D/\sqrt L})=o(1)\).
Since
\(|Q|^4=|Q^2|^2\), there exist constants \(m_2,M_4>0\) such that
\begin{equation}\label{moments}
 \mean{|Q(Y)|^2}\ge m_2,\qquad \mean{|Q(Y)|^4}\le M_4 .
\end{equation}
The fourth moment bound prevents the integral of \(|Q(Y)|^2\)
from concentrating on a set of small measure. To see this, put \(b=\sqrt{m_2/2}\) and
\[
 S_H=\{t\in I_H:|Q(Y(t))|\ge b\}.
\]
On the complement of \(S_H\) we have \(|Q(Y)|^2\le m_2/2\).
By \eqref{moments} and Cauchy--Schwarz on \(S_H\),
\[
 m_2\le\frac{m_2}{2}+\frac1H\int_{S_H}|Q(Y(t))|^2\,\dd t
       \le\frac{m_2}{2}+\sqrt{M_4}\left(\frac{|S_H|}{H}\right)^{1/2}.
\]
Thus \(|S_H|\ge\kappa_0 H\), where \(\kappa_0=m_2^2/(4M_4)>0\).

By Lemmas~\ref{mean} and~\ref{gram}, \(\sum_{j,k}\mean{|Y_{jk}|^2}\le C_1\)
for a constant \(C_1\). Consequently,
\[
 \left|\{t\in I_H:\norm{Y(t)}>R_0\}\right|\le C_1H/R_0^2 .
\]
Fix \(R_0\) so large that \(C_1/R_0^2<\kappa_0/4\). Remove these heights
and the exceptional set \(E_H\) of Proposition~\ref{approximation} from \(S_H\).
The remaining set has length at least \(\kappa_0 H/2\) for large \(H\).
On it \(\norm{X}\le R_0+1\) and \(\norm{X-Y}=o(1)\) uniformly.
Uniform continuity of \(Q\) on the closed polydisc of radius \(R_0+1\)
now gives
\[
 |Q(X)|\ge |Q(Y)|-|Q(X)-Q(Y)|\ge b/2.
\]
This is \eqref{good} with \(a=b/2,\ R=R_0+1\), and \(\kappa=\kappa_0/2\).
\end{proof}

\section*{Funding}
This work was supported by the Shandong Provincial Natural Science Foundation
[grant number ZR2026MS0010 to F.L.].

\section*{Acknowledgements}
Feng L\"u thanks Dr.~Jiaxing Huang for his suggestions during the
preparation of this paper.

\section*{Conflict of interest}
The authors declare no conflicts of interest.

\section*{Data availability}
No datasets were generated or analysed in this study.

\end{document}